\documentclass[12pt]{amsart}

\usepackage[utf8]{inputenc}
\usepackage[T1]{fontenc}
\usepackage{lmodern}
\usepackage{amsfonts, amsmath, amssymb, amsthm}
\usepackage{indentfirst}
\usepackage{xcolor}

\usepackage{mathrsfs}

\newtheorem{thm}{Theorem}
\newtheorem*{thm*}{Theorem}
\newtheorem{prp}[thm]{Proposition}
\newtheorem{lem}[thm]{Lemma}

\newtheorem{cor}[thm]{Corollary}

\newcommand{\el}[2]{\ensuremath{(#1,#2)^\omega}}
\newcommand{\elr}[3]{\ensuremath{(#1,#2)^\omega_{#3}}}
\newcommand{\oeo}{[\omega]^\omega}
\newcommand{\olo}{[\omega]^{<\omega}}
\newcommand{\eo}[1]{[#1]^\omega}
\newcommand{\lo}[1]{[#1]^{<\omega}}

\newcommand{\up}[1]{\mathord\uparrow_{#1}}
\newcommand{\down}[1]{\mathord\downarrow_{#1}}
\newcommand{\Stem}[3]{\mathrm{Stem}_{#1}(#2,#3)}
\newcommand{\Split}[3]{\mathrm{Split}_{#1}(#2,#3)}

\renewcommand{\le}{\leqslant}
\renewcommand{\ge}{\geqslant}

\newcommand{\sq}{\sqsubset}
\newcommand{\sqeq}{\sqsubseteq}
\renewcommand{\phi}{\varphi}
\renewcommand{\epsilon}{\varepsilon}

\newcommand{\restr}{\mathord{\restriction}}

\newcommand{\ms}{\ensuremath{\mathscr}}
\newcommand{\mc}{\ensuremath{\mathcal}}

\renewcommand{\rm}{\ensuremath{\mathrm}}
\newcommand{\goth}{\ensuremath{\mathfrak}}

\newcommand{\concat}{\ensuremath{{}^\frown}}

{
  \title[Functions with the Baire property on Ellentuck cubes]{
    \textbf{Functions with the Baire property on Ellentuck cubes}
  }

  \author{
    Sławomir Kusiński
  }
  \address{
    Faculty of Applied Mathematics,
    Silesian University of Technology,
    Kaszubska 23, 44-100 Gliwice Poland
  }
  \email{slawomir.kusinski@polsl.pl}

  \date{}
}

\begin{document}

  \begin{abstract}
    We study functions with the Baire property
    and partitions into meager sets
    on the finite powers of the Ellentuck space
    and on its countable power with three different topologies,
    most notably the stem-finite topology.
    Our main result characterizes the functions with the Baire property
    as those that are continuous in the classical topology
    on a comeager subset of some subcube of each Ellentuck cube.
    This generalizes theorems
    of B.~Aniszczyk, R.~Frankiewicz, and Sz.~Plewik,
    as well as of A.~Louveau and S.~G.~Simpson.
  \end{abstract}

  \subjclass[2020]{Primary 03E15; Secondary 54E52, 03E02, 28A05, 54H05, 54B10}

  \keywords{Ellentuck topology, product spaces, Baire property, non-measurable sets, Luzin's theorem, Ramsey's theorem}

  \maketitle

  \section{Introduction}\label{section:intro}{
    In this paper,
    we study functions with the Baire property
    and partitions into meager sets
    on finite and countable powers of the Ellentuck space.
    The Ellentuck space is the space \( \oeo \)
    with a topology introduced by E.~Ellentuck~\cite{Ellentuck},
    which connects Ramsey theory with Baire category.
    Ellentuck proved that the sets with the Baire property in this topology
    are exactly the completely Ramsey sets,
    and the meager sets are exactly the nowhere Ramsey sets.
    Our results extend three theorems
    about the Ellentuck space.
    Two of them concern \emph{CR-measurable} functions,
    i.e., functions for which
    the preimage of every open set is completely Ramsey.
    By Ellentuck's result,
    these are exactly the functions with the Baire property,
    which is the framework we work within.

    \begin{thm*}[A.~Louveau, S.~G.~Simpson, 1982,
      {\cite[Theorem~4]{LouveauSimpson}}]
      Let \( f \colon \oeo \to Y \),
      where \( Y \) is a metric space,
      be a CR-measurable function.
      Then there exists \( A \in \oeo \)
      such that the image \( f[\eo A] \)
      is separable.
    \end{thm*}

    Our main results,
    Theorems~\ref{thm:finite-luzin-classical}
    and~\ref{thm:finite-luzin-converse},
    generalize the following theorem
    of B.~Aniszczyk, R.~Frankiewicz, and Sz.~Plewik
    to all finite powers of the Ellentuck space with the product topology,
    and to the countable power of the Ellentuck space
    with the stem-finite topology,
    which is a topology on \( (\oeo)^\omega \)
    that lies strictly between the product and the box topology.

    \begin{thm*}[B.~Aniszczyk, R.~Frankiewicz, Sz.~Plewik, 1987,
      {\cite[Theorem~3]{AniszczykFrankiewiczPlewik}}]
      A function \( f \colon \oeo \to Y \),
      where \( Y \) is a metric space,
      is CR-measurable
      if and only if
      for every Ellentuck neighborhood \( \el{s}{A} \),
      there exists an Ellentuck neighborhood \( \el{s}{B} \)
      contained in \( \el{s}{A} \)
      such that \( f \restr_{\el{s}{B}} \) is classically continuous.
    \end{thm*}

    In Theorems~\ref{thm:finite-luzin-classical}
    and~\ref{thm:finite-luzin-converse},
    Ellentuck neighborhoods are replaced by \emph{coded sets},
    which form a special class of sets comeager in Ellentuck cubes.
    Theorem~\ref{thm:finite-luzin-classical} also
    gives a second-countable image on such a set.
    Our main tools are fusion-type arguments.

    As an intermediate result,
    we prove Theorem~\ref{thm:finite-partition},
    which is an analog of the following theorem for partitions.

    \begin{thm*}[A.~Louveau, S.~G.~Simpson, 1982,
      {\cite[Theorem~3]{LouveauSimpson}}]
      Let \( \ms A \) be a point-finite family
      of nowhere Ramsey subsets of \( \oeo \)
      such that for any \( \ms B \subseteq \ms A \)
      the union \( \bigcup \ms B \) is completely Ramsey.
      Then \( \bigcup \ms A \) is nowhere Ramsey.
    \end{thm*}
    
    For the countable power with the product or the box topology,
    the fusion argument does not carry over.
    Instead, we prove a more general criterion
    for the existence of subunions without the Baire property,
    Theorem~\ref{thm:piseq-partition},
    which gives the analog of Theorem~\ref{thm:finite-partition}
    for these topologies.

    We also show that \( (\oeo)^\omega \) with the stem-finite topology
    embeds into the Ellentuck space
    as a closed nowhere dense subspace,
    while with the product or the box topology,
    it does not.

    The research in this article is parallel to~\cite{HolubowskiKusinski},
    where another theorem from~\cite{AniszczykFrankiewiczPlewik}
    was generalized to products.
  }

  \section{Preliminaries}\label{section:preliminaries}{
    We use standard set-theoretic notation.
    For basic topological and set-theoretic notions,
    we refer to~\cite{KuratowskiTopology} and~\cite{JechSetTheory}.
    For \( X \subseteq \omega \),
    we write \( \eo X \) and \( \lo X \)
    for the families of all infinite and all finite subsets of \( X \),
    respectively.
    We adopt the convention that \( \max \emptyset = -1 \).
    For \( A \in \oeo \),
    let \( N(A) \in \omega^\omega \) be the increasing enumeration of \( A \).

    For \( s \in \olo \) and \( A \subseteq \omega \),
    we write \( s \sqeq A \) if \( s \) is an initial segment of \( A \),
    that is, \( s \subseteq A \)
    and every element of \( A \setminus s \) is greater than every element of \( s \).
    If, in addition, \( s \neq A \), we write \( s \sq A \).
    For \( s \in \olo \) and \( A \in \oeo \),
    let \( A / s = \{ a \in A \colon a > \max s \} \).

    For \( s \in \olo \) and \( A \in \oeo \) with \( \max s < \min A \), let
    \[
      \el s A = \{ B \in \oeo \colon s \subseteq B \subseteq s \cup A \}.
    \]
    Note that \( s \sq B \) for every \( B \in \el s A \).
    The sets \( \el s A \), called \emph{Ellentuck neighborhoods},
    form a base for a topology on \( \oeo \),
    introduced by Ellentuck~\cite{Ellentuck} and now called the \emph{Ellentuck topology}.
    Identifying subsets of \( \omega \) with their characteristic functions,
    we may regard \( \oeo \) as a subspace of the Cantor space \( 2^\omega \).
    Following Ellentuck,
    we call this subspace topology the \emph{classical topology}.
    The sets \( \el s {\omega / s} \), \( s \in \olo \),
    constitute a base for the classical topology.
    Since they are Ellentuck neighborhoods,
    the Ellentuck topology is finer than the classical one.
    In fact, the Ellentuck topology coincides with the topology
    that \( \oeo \) inherits from the Vietoris topology on \( \mc P(\omega) \),
    where \( \omega \) carries the discrete topology,
    see~\cite[Problem 2.7.20(a)]{Engelking}.
    It is known that unlike the classical topology,
    which is Polish,
    the Ellentuck topology is not metrizable.
    In fact,
    it is not even normal, see~\cite{PlewikRamsey} and~\cite{Keesling}.

    A set \( S \subseteq \oeo \) is \emph{completely Ramsey}
    if for every Ellentuck neighborhood \( \el s A \)
    there exists \( B \in \eo A \)
    such that \( \el s B \) is either contained in or disjoint from \( S \).
    A set \( S \subseteq \oeo \) is \emph{nowhere Ramsey}
    if for every Ellentuck neighborhood \( \el s A \)
    there exists \( B \in \eo A \)
    such that \( \el s B \) is disjoint from \( S \).
    Ellentuck~\cite{Ellentuck} proved that a set is completely Ramsey
    if and only if it has the Baire property with respect to the Ellentuck topology,
    and that it is nowhere Ramsey
    if and only if it is meager with respect to this topology.
    Since nowhere Ramsey sets are obviously nowhere dense,
    every set that is meager in the Ellentuck topology is nowhere dense.

    Let \( 1 \le d \le \omega \).
    For \( s \in (\olo)^d \) and \( A \in (\oeo)^d \)
    such that \( \max s(m) < \min A(m) \) for every \( m \in d \), let
    \[
      \el s A = \prod_{m \in d} \el {s(m)} {A(m)}.
    \]
    We call these sets \emph{Ellentuck cubes} (of dimension \( d \)).
    For \( d < \omega \), the Ellentuck cubes of dimension \( d \)
    form a base for the product topology on \( (\oeo)^d \),
    where each factor carries the Ellentuck topology.
    For \( d = \omega \),
    we consider three distinct topologies on \( (\oeo)^\omega \).
    An Ellentuck cube \( \el s A \) is a \emph{finite support Ellentuck cube}
    if \( s(m) = \emptyset \)
    and \( A(m) = \omega \)
    for all but finitely many \( m \in \omega \).
    An Ellentuck cube \( \el s A \) is a \emph{stem-finite Ellentuck cube}
    if \( s(m) = \emptyset \)
    for all but finitely many \( m \in \omega \).
    The three topologies on \( (\oeo)^\omega \) are the following.
    \begin{itemize}
      \item
        The \emph{box topology},
        given by the base
        consisting of all Ellentuck cubes,
      \item
        the \emph{stem-finite topology},
        given by the base
        consisting of all stem-finite Ellentuck cubes,
      \item
        the \emph{product topology},
        given by the base
        consisting of all finite support Ellentuck cubes.
    \end{itemize}
    Each of these bases contains the next one,
    so each topology is finer than the next one.
    Both inclusions are strict.
    Indeed,
    if \( s(m) = \emptyset \)
    and \( A(m) = \omega \setminus \{ 0 \} \)
    for \( m \in \omega \),
    then \( \el s A \) is open in the stem-finite topology
    and has empty interior in the product topology.
    Similarly,
    if \( s(m) = \{ 0 \} \)
    and \( A(m) = \omega \setminus \{ 0 \} \)
    for \( m \in \omega \),
    then \( \el s A \) is open in the box topology
    and has empty interior in the stem-finite topology.

    Unless stated otherwise,
    topological notions in \( (\oeo)^d \)
    (open, dense, meager, the Baire property)
    refer to the product of the Ellentuck topologies for \( d < \omega \),
    and to the stem-finite topology for \( d = \omega \).
    The product of the classical topologies
    is called the \emph{classical topology} on \( (\oeo)^d \).
    A \emph{subcube} of an Ellentuck cube
    is an Ellentuck cube contained in it.
    Note that \( \el s B \subseteq \el s A \)
    if and only if \( B(m) \subseteq A(m) \) for every \( m \in d \).

    If \( (\el {s_n} {A_n})_{n \in \omega} \)
    is a descending sequence of Ellentuck neighborhoods
    satisfying \( s_n \sq s_{n+1} \) for \( n \in \omega \),
    then the intersection \( \bigcap\limits_{n \in \omega} \el {s_n} {A_n} \)
    is always a singleton \( \{ \bigcup\limits_{n \in \omega} s_n \} \).
    Thus, \( (\oeo)^d \) is a Baire space for every \( d \le \omega \).
    For \( d = \omega \),
    this holds for all three topologies.
    This is not automatic,
    since a product of two Baire spaces need not be Baire,
    see~\cite{Oxtoby} and~\cite{FleissnerKunen}.
    In particular, every set comeager in an open Ellentuck cube
    is non-meager and dense in this cube.

    In contrast to the case \( d = 1 \),
    for \( d \ge 2 \) a meager subset of \( (\oeo)^d \)
    need not be nowhere dense.
    For \( n \in \omega \), let
    \[
      S_n = \{ (A_0, A_1) \in (\oeo)^2 \colon
        N(A_0)(k) < N(A_1)(k) \mbox{ for } k \ge n \},
    \]
    and let \( S = \bigcup_{n \in \omega} S_n \).
    Whether \( N(A_0)(k) \ge N(A_1)(k) \) holds depends only on
    finitely many elements of \( A_0 \) and \( A_1 \),
    so each \( S_n \) is closed, even in the classical topology.
    To see that \( S_n \) is nowhere dense,
    let \( \el {s_0} {A_0} \times \el {s_1} {A_1} \) be an Ellentuck cube
    and put \( k = \max(n, |s_0|, |s_1|) \).
    Extend \( s_1 \) by elements of \( A_1 \) to a set \( t_1 \)
    with \( |t_1| = k+1 \).
    Then the subcube \( \el {s_0} {A_0 / t_1} \times \el {t_1} {A_1 / t_1} \)
    is disjoint from \( S_n \).
    It follows that \( S \) is meager.
    To see that it is also dense,
    let \( \el {s_0} {A_0} \times \el {s_1} {A_1} \) be an Ellentuck cube
    and let \( B_0 \in \el {s_0} {A_0} \).
    Choose \( a_0 < a_1 < \dots \) in \( A_1 \)
    with \( a_i > N(B_0)(|s_1| + i) \)
    and put \( B_1 = s_1 \cup \{ a_i \colon i \in \omega \} \).
    Then \( N(B_1)(k) > N(B_0)(k) \) for all \( k \ge |s_1| \),
    so \( (B_0, B_1) \in S_{|s_1|} \).
    Thus, \( S \) cannot be nowhere dense.
    Furthermore, for every \( A_0 \in \oeo \),
    the section
    \( \{ A_1 \in \oeo \colon (A_0, A_1) \in S \} \)
    is comeager.
    That is the case,
    because for every Ellentuck neighborhood \( \el s B \),
    there exists \( C \in \eo B \) satisfying
    \( N(A_0)(|s| + k) < N(C)(k) \) for \( k \in \omega \),
    so \( \{ A_0 \} \times \el s C \subseteq S_{|s|} \).
    Hence, \( (\oeo, \oeo) \)
    is not a Kuratowski--Ulam pair,
    see~\cite{FremlinNatkaniecReclaw}.

    For \( 2 < d \le \omega \),
    the set \( S \times (\oeo)^{d \setminus 2} \)
    is dense.
    It is also meager,
    since \( S_n \times (\oeo)^{d \setminus 2} \) is closed and nowhere dense
    for every \( n \in \omega \).
  }
  
  \section{The Baire property in powers of the Ellentuck space}\label{section:finite}{
    Throughout this section, we fix \( 1 \le d \le \omega \),
    and all Ellentuck cubes considered are assumed to be stem-finite.
    The latter is a restriction only for \( d = \omega \).

    \subsection{Fusion}\label{subsection:finite-fusion}{
      For \( B \in \oeo \) and \( n \in \omega \), let
      \[
        B \down n = \{ N(B)(k) \colon k < n \}
        \quad \text{and} \quad
        B \up n = \{ N(B)(k) \colon k \ge n \}.
      \]
      The set \( B \down n \) is the initial segment of \( B \) of size \( n \),
      and \( B \up n = B / (B \down n) = B \setminus (B \down n) \).
      For elements of \( (\olo)^d \) and \( (\oeo)^d \),
      the operations \( \cup \), \( \cap \), and \( / \),
      as well as the relations \( \subseteq \) and \( \sqeq \)
      are applied coordinatewise.
      Moreover,
      for \( d < \omega \),
      the operations \( \down n \) and \( \up n \)
      are also applied coordinatewise.
      For \( d = \omega \),
      let
      \[
        (B \down n)(m) = \begin{cases}
          B(m) \down n & \mbox{ for } m < n,\\
          \emptyset & \mbox{ for } m \ge n,
        \end{cases}
      \]
      and \( B \up n = B / (B \down n) = B \setminus (B \down n) \).

      Let \( \el s A \) be an Ellentuck cube.
      For \( n \in \omega \),
      let \( \Stem n s A \) be the set of all \( t \in (\olo)^d \) such that
      \( s \subseteq t \subseteq s \cup (A\down n)  \),
      and let
      \[
        \Split n s A = \{ \el t {A \up n} \colon t \in \Stem n s A \}
      \]
      and \( \Split {} s A = \bigcup_{n \in \omega} \Split n s A \).
      Each member of \( \Split {} s A \) is a subcube of \( \el s A \),
      and all cubes in \( \Split n s A \) have the same tail \( A \up n \).
      For \( B \in \el s A \) and \( t \in \Stem n s A \),
      we have \( B \in \el t {A \up n} \) if and only if
      \( t(m) = B(m) \cap (s(m) \cup (A \down n)(m)) \) for every \( m \in d \).
      It follows easily that
      each \( \Split n s A \) is a partition of \( \el s A \)
      into \( 2^{nd} \) subcubes
      (in the case \( d = \omega \) into \(2^{n^2}\) subcubes),
      \( \Split {n+1} s A \) refines \( \Split n s A \),
      and \( \Split {} s A \) is a clopen base
      for the classical topology on \( \el s A \).

      Let \( \ms O \) be a family of subsets of \( (\oeo)^d \).
      An Ellentuck cube \( \el s A \)
      \emph{accepts} \( \ms O \) if it is contained in a member of \( \ms O \),
      \emph{rejects} \( \ms O \) if no subcube \( \el s B \) of \( \el s A \)
      accepts \( \ms O \),
      and \emph{decides} \( \ms O \) if it accepts or rejects \( \ms O \),
      see~\cite{GalvinPrikry}.
      These properties pass from \( \el s A \)
      to its subcubes with the same stem \( s \).

      \begin{lem}\label{lem:finite-fusion}
        Let \( \el s A \) be an Ellentuck cube,
        and let \( \ms O_n \)
        be families of subsets of \( (\oeo)^d \)
        for \( n \in \omega \).
        Then there is a subcube \( \el s B \) of \( \el s A \)
        such that for all \( k \le n < \omega \),
        every cube in \( \Split n s B \) decides \( \ms O_k \).
      \end{lem}
      \begin{proof}
        Let \( B_0 = A \).
        We proceed by induction on \( n \in \omega \).
        Given \( B_n \),
        let \( (k_l, t_l) \) for \( l < L \)
        enumerate \( (n+1) \times \Stem n s {B_n} \),
        and put \( B_n^0 = B_n \up n \).
        We use a finite subinduction on \( l < L \).
        If some subcube \( \el {t_l} {C} \)
        of~\( \el {t_l} {B_n^l}\)
        accepts \( \ms O_{k_l} \),
        let \( B_n^{l+1} = C \).
        Otherwise,
        let \( B_n^{l+1} = B_n^l \).
        In both cases,
        \( \el {t_l} {B_n^{l+1}} \) decides \( \ms O_{k_l} \).
        Put \( B_{n+1} = (B_n \down n) \cup B_n^{L} \).

        Let
        \[
          B = \bigcap\limits_{n \in \omega} B_n
          = \bigcup\limits_{n \in \omega} B_n \down n.
        \]
        Since \( B_k \down n = B_n \down n \)
        for \( k \ge n \),
        we have \( B \down n = B_n \down n \)
        for every \( n \in \omega \).
        Hence, \( \Stem n s B = \Stem n s {B_n} \),
        and each cube \( \el {t} {B \up n} \in \Split n s B \),
        being a subcube of \( \el {t} {B_{n+1} \up n} \),
        decides \( \ms O_{k} \) for \( k \le n \)
        by the construction of \( B_{n+1} \).
      \end{proof}

      \begin{cor}\label{cor:finite-fusion}
        Let \( \el s A \) be an Ellentuck cube,
        and let \( \ms O_n \)
        be families of pairwise disjoint open subsets of \( (\oeo)^d \)
        for \( n \in \omega \).
        Then there is a subcube \( \el s B \) of \( \el s A \)
        such that \( O \cap \el s B \) is classically open in \( \el s B \)
        for every \( O \in \bigcup_{n \in \omega} \ms O_n \),
        and only countably many elements of \( \bigcup_{n \in \omega} \ms O_n \)
        meet \( \el s B \).
      \end{cor}
      \begin{proof}
        Let \( \el s B \) be as in Lemma~\ref{lem:finite-fusion}.
        Fix \( O \in \ms O_n \) and \( C \in O \cap \el s B \),
        and take \( k \in \omega \) with
        \( \el {C \down k} {C \up k} \subseteq O \).
        Choose \( l \ge n \) such that
        \( C \down k \subseteq s \cup (B \down l) \),
        and let \( t = C \cap (s \cup (B \down l)) \).
        Then \( t \in \Stem l s B \), \( C \in \el t {B \up l} \),
        and \( C \down k \sqeq t \sqeq C \) coordinatewise,
        so \( \el t {C / t} \) is a subcube of \( \el t {B \up l} \)
        contained in \( \el {C \down k} {C \up k} \subseteq O \).
        Thus, \( \el t {B \up l} \) does not reject \( \ms O_n \),
        so it is contained in \( O \),
        since elements of \( \ms O_n \) are pairwise disjoint.
        Hence, \( O \cap \el s B \) is a union of elements of \( \Split {} s B \),
        so it is classically open in \( \el s B \).

        Moreover, each \( O \in \ms O_n \) meeting \( \el s B \)
        contains a member of the countable family \( \Split {} s B \),
        and each such member lies in at most one element of \( \ms O_n \).
      \end{proof}
    }

    \subsection{Coded sets}\label{subsection:finite-coded}{
      A set \( P \subseteq (\oeo)^d \) is \emph{coded} in
      an Ellentuck cube \( \el s A \)
      if there are families \( \ms T_n \subseteq \Split {} s A \)
      for \( n \in \omega \)
      such that \( P = \bigcap_{n \in \omega} \bigcup \ms T_n \)
      and \( P \) is dense in \( \el s A \).
      We denote the family of all sets coded in some Ellentuck cube
      by \( \ms C_d \).
      Since \( \Split {} s A \) is countable
      and every Ellentuck cube is coded in itself,
      we have \( |\ms C_d| = \goth c \).
      If \( P \) is coded in \( \el s A \),
      then each \( \bigcup \ms T_n \) is open and dense in \( \el s A \),
      so \( P \) is comeager in \( \el s A \).
      Hence, \( P \) has the Baire property and is non-meager.
      In fact, \( P \) is a dense \( \rm G_\delta \) subset of \( \el s A \)
      in the classical topology.

      \begin{prp}\label{prp:coded-mb}
        A set with the Baire property
        contains a coded set if and only
        if it is non-meager.
      \end{prp}
      \begin{proof}
        A set containing a coded set is non-meager.
        Conversely, let \( T \) be a non-meager set with the Baire property.
        Then \( T = U \triangle S \),
        where \( U \) is open
        and \( S \subseteq \bigcup_{n \in \omega} S_n \)
        for some closed nowhere dense sets \( S_n \).
        As \( T \) is non-meager, \( U \neq \emptyset \),
        so we can choose an Ellentuck cube \( \el s A \subseteq U \).
        Let \( \el s B \) be as in Corollary~\ref{cor:finite-fusion}
        for \( \ms O_n = \{ (\oeo)^d \setminus S_n \} \),
        and let \( \ms T_n \) consist of the members of \( \Split {} s B \)
        contained in \( \el s B \setminus \bigcup_{k \le n} S_k \).
        The latter set is classically open in \( \el s B \),
        so it is equal to \( \bigcup \ms T_n \).
        Thus,
        \( P = \el s B \setminus \bigcup_{n \in \omega} S_n
        = \bigcap_{n \in \omega} \bigcup \ms T_n \)
        is dense in \( \el s B \),
        so \( P \) is a coded set contained in \( U \setminus S \subseteq T \).
      \end{proof}

      By Proposition~\ref{prp:coded-mb}
      and the Banach category theorem,
      see~\cite{Banach} and~\cite[p. 82]{KuratowskiTopology},
      the family
      \[
        \mc S(\ms C_d) = \left\{
          S \subseteq (\oeo)^d \colon
          \forall_{P \in \ms C_d}
          \exists_{Q \in \ms C_d} \,
          (Q \subseteq P \cap S \mbox{ or } Q \subseteq P \setminus S)
        \right\}
      \]
      is exactly the family of sets with the Baire property,
      and the family
      \[
        \mc S_0(\ms C_d) = \left\{
          S \subseteq (\oeo)^d \colon
          \forall_{P \in \ms C_d}
          \exists_{Q \in \ms C_d} \,
          Q \subseteq P \setminus S
        \right\}
      \]
      is exactly the family of meager sets,
      see~\cite{BalcerzakBartoszewiczCiesielski}
      and~\cite{BalcerzakBartoszewiczRzepeckaWronski}.
      For more on connections between measurability and continuity in this framework,
      see~\cite{BartoszewiczKotlicka}.
    }

    \subsection{Partitions into meager sets}\label{subsection:finite-partitions}{
      By~\cite[pp. 52--53, Theorem 8.38]{Kechris},
      for every function \( f \colon X \to Y \),
      where \( X \) is a topological space
      and \( Y \) is a second countable space,
      with the Baire property,
      there exists a meager subset \( S \) of \( X \)
      such that \( f \restr_{X \setminus S} \) is continuous.
      This generalizes theorems of
      O.~Nikodym~\cite{Nikodym}
      and~K.~Kuratowski~\cite{KuratowskiContinuous},
      which are Baire category analogs of Luzin's theorem~\cite{Luzin}.
      We will use this fact in a few of our proofs.

      \begin{thm}\label{thm:finite-partition}
        Let \( O \) be a non-meager subset of \( (\oeo)^d \)
        with the Baire property.
        Then for any partition \( \ms A \)
        of \( O \) into meager sets,
        there exists \( \ms B \subset \ms A \)
        such that the union \( \bigcup \ms B \) does not have the Baire property.
      \end{thm}
      \begin{proof}
        Suppose that \( \ms A \)
        is a partition of \( O \) into meager sets
        such that for any \( \ms B \subset \ms A \),
        the union \( \bigcup \ms B \) has the Baire property.
        Since \( |\ms A| \le |O| \le |(\oeo)^d| = \goth c \),
        there exists an injection \( e \colon \ms A \to 2^\omega \).
        Fix \( z \in 2^\omega \)
        and define \( f \colon (\oeo)^d \to 2^\omega \) by
        \[
          f(x) = \begin{cases}
            e(T) & \mbox{ for } x \in T \in \ms A,\\
            z & \mbox{ for } x \not\in O.
          \end{cases}
        \]
        For any \( \sigma \in 2^{<\omega} \),
        the set \( f^{-1}[[\sigma]] \)
        is equal to
        \(\bigcup e^{-1}[[\sigma]] \cup ((\oeo)^d \setminus O) \)
        when \( \sigma \subset z \),
        and to
        \(\bigcup e^{-1}[[\sigma]] \)
        otherwise.
        In either case,
        it has the Baire property,
        so \( f \) has the Baire property.
        Since \( 2^\omega \) is second countable,
        by~\cite[Theorem 8.38]{Kechris},
        there exists a meager set \( S \)
        such that \( f \restr_{(\oeo)^d \setminus S} \)
        is continuous.

        Let \( P = \bigcap_{n \in \omega} \bigcup \ms T_n \subseteq O \setminus S \)
        be coded in \( \el s A \).
        We claim that \( |f[P]| = \goth c \).
        Put \( \el {t_\emptyset} {B_\emptyset} = \el s A \).
        We proceed by induction on \( n \in \omega \).
        Assume inductively that we have defined
        subcubes \( \el {t_\sigma} {B_\sigma} \)
        of \( \el s A \)
        for \( \sigma \in 2^n \).
        The set \( P \cap \el {t_\sigma} {B_\sigma} \) is non-meager,
        so there exist \( x_0, x_1 \in P \cap \el {t_\sigma} {B_\sigma} \)
        with \( f(x_0) \neq f(x_1) \).
        Choose \( \tau_0, \tau_1 \in 2^{<\omega} \)
        such that \( [\tau_0] \cap [\tau_1] = \emptyset \)
        and \( f(x_i) \in [\tau_i] \) for \( i \in 2 \).
        By continuity of \( f \) on \( (\oeo)^d \setminus S \),
        there exists \( k > \max\limits_{m \in d} |t_\sigma(m)| \) such that
        \( \el {x_i \down k} {x_i \up k} \subseteq
        \el {t_\sigma} {B_\sigma} \cap \bigcup \ms T_n \)
        and \( \el {x_i \down k} {x_i \up k} \setminus S \subseteq f^{-1}[[\tau_i]] \)
        for \( i \in 2 \).
        Put
        \( \el {t_{\sigma\concat i}} {B_{\sigma\concat i}} = \el {x_i \down k} {x_i \up k} \)
        for \( i \in 2 \).

        For \( y \in 2^\omega \),
        let \( x_y \) be the unique point in
        \( \bigcap\limits_{n \in \omega} \el {t_{y \restr_n}} {B_{y \restr_n}}\).
        Then \( x_y \in \bigcup \ms T_n \)
        for \( n \in \omega \),
        so \( x_y \in P \).
        If \( y_0, y_1 \in 2^\omega \) are distinct,
        let \( n = \min \{ k \in \omega \colon y_0(k) \neq y_1(k) \} \).
        Then \( f(x_{y_0}) \) and \( f(x_{y_1}) \) lie in the disjoint sets
        \( [\tau_0] \) and \( [\tau_1] \) chosen for
        \( \sigma = y_0 \restr_n \).
        Thus, \( |f[P]| = \goth c \).

        We now use a Bernstein-type construction,
        see~\cite{Bernstein}.
        Let \( \{ P_\alpha \colon \alpha \in \goth c \} \)
        enumerate the coded subsets of \( O \setminus S \).
        For \( \alpha \in \goth c \),
        choose distinct \( y_\alpha, z_\alpha \) in
        \( f[P_\alpha] \setminus \bigcup \{ \{y_\beta, z_\beta\} \colon \beta < \alpha \}\).
        Let \( Y = \{ y_\alpha \colon \alpha \in \goth c \} \)
        and \( Z = \{ z_\alpha \colon \alpha \in \goth c \} \).
        The sets \( Y \) and \( Z \) are disjoint, so
        \[
          Q = (O \setminus S) \cap f^{-1}[Y] = \bigcup e^{-1}[Y] \setminus S
        \]
        and
        \[
          R = (O \setminus S) \cap f^{-1}[Z] = \bigcup e^{-1}[Z] \setminus S
        \]
        are disjoint sets with the Baire property
        contained in \( O \setminus S \).
        Since
        both \( Q \) and \( R \)
        meet every coded subset of \( O \setminus S \),
        neither of them contains a coded set,
        so \( Q \cup R \) is meager.
        At the same time,
        \( O \setminus (S \cup Q \cup R) \)
        does not contain a coded set,
        so it is meager as well.
        Thus, \( O \) is meager,
        a contradiction.
      \end{proof}
      Theorem~\ref{thm:finite-partition} also follows from a result
      of T.~Banakh, R.~Rałowski, and Sz.~Żeberski~\cite{BanakhRalowskiZeberski},
      which generalizes results
      of J.~Brzuchowski, J.~Cichoń, E.~Grzegorek,
      and Cz.~Ryll-Nardzewski~\cite{BrzuchowskiCichonGrzegorekRyllNardzewski}.
      Indeed,
      the classical topology is Polish,
      all Ellentuck cubes are classically closed,
      and each coded set is a classical \( \rm{G}_\delta \)
      subset of some Ellentuck cube,
      so it is classically Borel.
      Then~\cite[p.~17, Theorem~7.5]{BanakhRalowskiZeberski}
      applied to \( \mc S(\ms C_d) \)
      and \( \mc S_0(\ms C_d) \)
      shows that every point-finite family of meager sets
      with a non-meager union
      has a subunion without the Baire property.

      A.~Emeryk, R.~Frankiewicz, and W.~Kulpa
      showed in~\cite[Lemma~2]{EmerykFrankiewiczKulpa1}
      that for an arbitrary topological space \( X \)
      the following conditions are equivalent.
      \begin{itemize}
        \item[(\(*\))]
          For every non-empty open set \( U \subseteq X \),
          every meager set \( S \subseteq X \)
          and every partition \( \ms A \) of \( U \setminus S \)
          into meager sets,
          there exists a family \( \ms B \subset \ms A \)
          such that \( \bigcup \ms B \)
          does not have the Baire property.
        \item[(\(**\))]
          For every function \( f \colon X \to Y \),
          where \( Y \) has a \( \sigma \)-disjoint base,
          with the Baire property,
          there exists a meager set \( S \subseteq X \)
          such that \( f \restr_{X \setminus S} \)
          is continuous.
      \end{itemize}
      Here,
      by a \( \sigma \)-disjoint base
      we mean a base that is a countable union
      of families consisting of pairwise disjoint sets.
      Every metrizable space has such a base,
      see~\cite[Theorem~4.4.3]{Engelking} and~\cite{Stone}.
      We immediately get the following.

      \begin{cor}\label{cor:finite-luzin}
        For any function \( f \colon (\oeo)^d \to Y \),
        where \( Y \) is a space with a \(\sigma\)-disjoint base,
        with the Baire property,
        there exists a meager set \( S \)
        such that \( f \restr_{(\oeo)^d \setminus S} \) is continuous.
      \end{cor}
    }

    \subsection{Local classical continuity}\label{subsection:finite-local}{
      We now show that a function with the Baire property
      is classically continuous on a coded subset of every Ellentuck cube.

      \begin{thm}\label{thm:finite-luzin-classical}
        Let \( f \colon (\oeo)^d \to Y \),
        where \( Y \) is a space
        with a \(\sigma\)-disjoint base \( \ms B = \bigcup\limits_{n \in \omega} \ms B_n \),
        be a function with the Baire property.
        For any Ellentuck cube \( \el s A \)
        there exists a subcube \( \el s B \subseteq \el s A \)
        and a set \( P \) coded in \( \el s B \)
        such that \( f \restr_P \) is classically continuous
        and \( f[P] \) meets only countably many sets in each \( \ms B_n \).
      \end{thm}
      \begin{proof}
        By Corollary~\ref{cor:finite-luzin},
        there exists a meager set \( S \)
        such that \( f \restr_{(\oeo)^d \setminus S} \) is continuous.
        For any \( V \in \ms B \),
        there is an open set \( U_V \subseteq (\oeo)^d \)
        such that \( f^{-1}[V] \setminus S = U_V \setminus S \).
        For distinct \( V_0, V_1 \in \ms B_n \),
        we have \( U_{V_0} \cap U_{V_1} \subseteq S \),
        so \( U_{V_0} \cap U_{V_1} = \emptyset \).
        Choose closed nowhere dense sets \( S_n \)
        for \( n \in \omega \)
        such that \( S \subseteq \bigcup\limits_{n \in \omega} S_n \),
        and put
        \begin{align*}
          \ms O_{2n} &= \{ U_V \colon V \in \ms B_n \},\\
          \ms O_{2n + 1} &= \{ (\oeo)^d \setminus S_n \}.
        \end{align*}
        Fix an Ellentuck cube \( \el s A \),
        and let \( \el s B \) be as in Corollary~\ref{cor:finite-fusion}
        for \( \el s A \) and the families \( \ms O_n \).
        The set
        \[
          P = \el s B \setminus \bigcup\limits_{n \in \omega} S_n
        \]
        is coded in \( \el s B \) and \( P \cap S = \emptyset \).
        For any \( V \in \ms B \),
        we have \( P \cap f^{-1}[V] = P \cap U_V \)
        and \( U_V \cap \el s B \)
        is classically open in \( \el s B \).
        Hence, \( f \restr_P \) is classically continuous.
        Moreover,
        if \( V \in \ms B_n \)
        meets \( f[P] \),
        then \( U_V \) meets \( \el s B \).
        Since only countably many elements of each \( \ms O_{2n} \)
        meet \( \el s B \),
        and elements of \( \ms B_n \) are pairwise disjoint,
        only countably many elements of \( \ms B \) meet \( f[P] \).
      \end{proof}

      It is worth observing that in the proof above,
      the image \( f[P] \) is second countable,
      so it is also separable.
      For \( d = 1 \),
      if \( P \) is coded in an Ellentuck cube \( \el s B \),
      then it contains a subcube \( \el s C \) of \( \el s B \).
      Indeed,
      \( \el s B \setminus P \) is meager,
      and thus nowhere Ramsey.
      This recovers both~\cite[Theorem~4]{LouveauSimpson}
      and~\cite[Theorem~3]{AniszczykFrankiewiczPlewik}.
      For \( d \ge 2 \),
      the coded set in Theorem~\ref{thm:finite-luzin-classical}
      cannot be replaced by an Ellentuck cube.
      Indeed,
      the characteristic function of a dense meager set,
      like the one in Section~\ref{section:preliminaries},
      has the Baire property,
      but it is not continuous,
      and thus not classically continuous,
      on any Ellentuck cube.

      Corollary~\ref{cor:finite-luzin} and Theorem~\ref{thm:finite-luzin-classical}
      have the following common converse.

      \begin{thm}\label{thm:finite-luzin-converse}
        Let \( f \colon (\oeo)^d \to Y \),
        where \( Y \) is a topological space,
        be a function such that
        any Ellentuck cube
        contains a non-meager set \( O \) with the Baire property
        such that \( f \restr_O \) is continuous.
        Then \( f \) has the Baire property.
      \end{thm}
      \begin{proof}
        Let \( V \subseteq Y \) be open,
        let \( Q \) be coded in an Ellentuck cube \( \el s A \),
        and let \( O \subseteq \el s A \) be a non-meager set 
        with the Baire property
        such that \( f \restr_O \) is continuous.
        We will show that there exists a coded subset of \( Q \)
        that is contained in or disjoint from \( f^{-1}[V] \).
        By continuity,
        the set \( O \cap f^{-1}[V] \) is open in \( O \),
        so it has the Baire property.
        Since \( O \) is non-meager
        and \( Q \) is comeager in \( \el s A \),
        one of the sets
        \( Q \cap O \cap f^{-1}[V] \)
        and
        \( Q \cap O \setminus (f^{-1}[V]) \)
        is non-meager,
        so by Proposition~\ref{prp:coded-mb},
        it contains a coded set.
        Thus,
        \( f^{-1}[V] \in \mc S(\ms C_d) \),
        so it has the Baire property.
      \end{proof}
    }
  }

  \section{The three topologies on the countable power}\label{section:infinite}{
    The proofs in Section~\ref{section:finite}
    rely on the fact that the cubes
    \( \el {A \down n} {A \up n} \),
    for \( n \in \omega \),
    form a neighborhood base at \( A \).
    In the product and the box topology,
    this is not the case,
    so the fusion arguments
    do not carry over to these topologies.
    For partitions into meager sets,
    we instead prove a more general criterion
    that works for them.
    We also consider the existence of embeddings
    of \( (\oeo)^\omega \)
    with each of the three topologies
    into the Ellentuck space.

    \subsection{Partitions into meager sets and \(pi\)-bases}\label{subsection:infinite-piseq}{
      A family \( \ms U \) of non-empty open subsets
      of a topological space \( X \)
      is a \emph{\( \pi \)-base} of \( X \)
      if every non-empty open subset of \( X \)
      contains a member of \( \ms U \).
      The hypothesis of the following theorem
      is similar to the notion of pseudo-completeness
      considered by Oxtoby~\cite{Oxtoby},
      and to the notion of pseudobasical completeness
      considered in~\cite{EmerykFrankiewiczKulpa2}.

      \begin{thm}\label{thm:piseq-partition}
        Let \( X \) be a topological space of cardinality at most \( \goth c \),
        and let \( \ms U_n \)
        be \( \pi \)-bases of \( X \)
        of cardinality at most \( \goth c \)
        for \( n \in \omega \)
        such that
        \( \bigcap\limits_{n \in \omega} U_n \neq \emptyset \)
        whenever \( U_n \in \ms U_n \)
        and \( U_{n+1} \subseteq U_n \)
        for \( n \in \omega \).
        Then
        \begin{enumerate}
          \item
            \( X \) is a Baire space,
          \item
            for any non-meager set \( O \subseteq X \) with the Baire property
            and for any partition \( \ms A \)
            of \( O \) into meager sets,
            there exists \( \ms B \subset \ms A \)
            such that the union \( \bigcup \ms B \) does not have the Baire property.
        \end{enumerate}
      \end{thm}
      \begin{proof}
        Let \( W \) be a non-empty open set,
        and let \( S_n \) be closed and nowhere dense sets
        for \( n \in \omega \).
        Choose \( U_0 \in \ms U_0 \)
        such that \( U_0 \subseteq W \setminus S_0 \),
        and at stage \( n \in \omega \),
        choose \( U_{n+1} \in \ms U_{n+1} \)
        such that \( U_{n+1} \subseteq U_n \setminus S_n \).
        By hypothesis,
        \( \bigcap\limits_{n \in \omega} U_n \)
        is a non-empty subset of
        \( W \setminus \bigcup\limits_{n \in \omega} S_n \).
        Thus, \( X \) is a Baire space.

        Suppose that \( \ms A \) is a partition
        into meager sets
        of a non-meager set \( O \) with the Baire property
        such that for any \( \ms B \subseteq \ms A \),
        the union \( \bigcup \ms B \) has the Baire property.
        Since \( |\ms A| \le |X| \le \goth c \),
        there exists an injection \( e \colon \ms A  \to 2^\omega \).
        Fix \( z \in 2^\omega \)
        and define \( f \colon X \to 2^\omega \) by
        \[
          f(x) = \begin{cases}
            e(T) & \mbox{ for } x \in T \in \ms A,\\
            z & \mbox{ for } x \not\in O.
          \end{cases}
        \]
        As in the proof of Theorem~\ref{thm:finite-partition},
        the function \( f \) has the Baire property.
        By~\cite[Theorem 8.38]{Kechris},
        there exists a meager set \( S \)
        such that \( f \restr_{X \setminus S} \)
        is continuous.

        Let \( \ms P \) be the family of all sets of the form
        \[
          P = \bigcup_{y \in 2^\omega} \bigcap_{n \in \omega} U_{y \restr_n},
        \]
        where \( U_\sigma \in \ms U_{|\sigma|} \)
        for \( \sigma \in 2^{<\omega} \),
        such that \( P \subseteq O \setminus S \)
        and \( |f[P]| = \goth c \).
        Since \( |\ms U_n| \le \goth c \) for \( n \in \omega \),
        we have \( |\ms P| \le \goth c^\omega = \goth c \).
        We claim that every non-meager subset \( O' \subseteq O \setminus S \)
        with the Baire property
        contains a member of \( \ms P \).
        Indeed,
        let \( O' = U \triangle T \),
        where \( U \) is open
        and \( T \) is meager,
        and choose closed nowhere dense sets \( T_n \) for \( n \in \omega \)
        such that \( T \subseteq \bigcup\limits_{n \in \omega} T_n \).
        Since \( O' \) is non-meager,
        we have \( U \neq \emptyset \),
        so we can choose \( U_\emptyset \in \ms U_0 \)
        such that \( U_\emptyset \subseteq U \setminus T_0 \).
        We proceed by induction on \( n \in \omega \).
        Assume that \( U_\sigma \in \ms U_n \)
        is defined for some \( \sigma \in 2^n \).
        Since \( X \) is Baire,
        the set \( U_\sigma \setminus \bigcup\limits_{k \in \omega} T_k \)
        is non-meager.
        Moreover,
        it is contained in \( U \setminus T \subseteq O' \),
        and since the members of \( \ms A \) are meager,
        there exist \( x_0, x_1 \in U_\sigma \cap O' \)
        such that \( f(x_0) \neq f(x_1) \).
        Choose \( \tau_0, \tau_1 \in 2^{<\omega} \)
        such that \( [\tau_0] \cap [\tau_1] = \emptyset \)
        and \( f(x_i) \in [\tau_i] \) for \( i \in 2 \).
        Since \( f \) is continuous on \( O' \subseteq O \setminus S \),
        there exist open sets \( W_0, W_1 \)
        such that \( x_i \in W_i \)
        and \( W_i \cap O' \subseteq f^{-1}[[\tau_i]] \)
        for \( i \in 2 \).
        Choose \( U_{\sigma\concat i} \in \ms U_{n+1} \)
        such that
        \( U_{\sigma\concat i} \subseteq (W_i \cap U_\sigma) \setminus T_{n+1} \)
        for \( i \in 2 \).
        Put
        \[
          P = \bigcup_{y \in 2^\omega} \bigcap_{n \in \omega} U_{y \restr_n}.
        \]
        Clearly, \( P \subseteq O' \).
        By hypothesis,
        we have \( P_y = \bigcap_{n \in \omega} U_{y \restr_n} \neq \emptyset \)
        for \( y \in 2^\omega \).
        By construction,
        for distinct \( y_0, y_1 \in 2^\omega \),
        we have \( f[P_{y_0}] \cap f[P_{y_1}] = \emptyset \).
        Thus, \( |f[P]| = \goth c \),
        so \( P \in \ms P \).

        As in the proof of Theorem~\ref{thm:finite-partition},
        we use a Bernstein-type construction.
        Let \( \kappa = |\ms P| \),
        and let \( \{ P_\alpha \colon \alpha \in \kappa \} \)
        enumerate \( \ms P \).
        For \( \alpha \in \kappa \),
        choose distinct \( y_\alpha, z_\alpha \) in
        \( f[P_\alpha] \setminus \bigcup \{ \{y_\beta, z_\beta\} \colon \beta < \alpha \}\).
        Let \( Y = \{ y_\alpha \colon \alpha \in \kappa \} \)
        and \( Z = \{ z_\alpha \colon \alpha \in \kappa \} \).
        The sets \( Y \) and \( Z \) are disjoint, so
        \[
          Q = (O \setminus S) \cap f^{-1}[Y] = \bigcup e^{-1}[Y] \setminus S
        \]
        and
        \[
          R = (O \setminus S) \cap f^{-1}[Z] = \bigcup e^{-1}[Z] \setminus S
        \]
        are disjoint sets with the Baire property
        contained in \( O \setminus S \).
        Each of them meets every member of \( \ms P \),
        so none of the sets \( Q \), \( R \),
        and \( O \setminus (S \cup Q \cup R) \)
        contains a member of \( \ms P \).
        By the claim,
        all these sets are meager.
        Thus, \( O \) is meager,
        a contradiction.
      \end{proof}

      If \( \ms U \) is the set of all Ellentuck cubes
      (resp.~finite support Ellentuck cubes), 
      then
      \[
        \ms U_n = \{ \el s A \in \ms U \colon |s(m)| \ge n \mbox{ for } m \le n \}
      \]
      are bases equivalent to \( \ms U \).
      They satisfy the hypothesis of Theorem~\ref{thm:piseq-partition}.
      Indeed,
      if \( \el {s_n} {A_n} \in \ms U_n \) for \( n \in \omega \)
      form a descending sequence,
      then \( |s_n(m)| \ge n \) for \( n \ge m \),
      so, as in Section~\ref{section:preliminaries},
      the intersection of the sequence is the singleton
      \( \{ ( \bigcup_{n \in \omega} s_n(m) )_{m \in \omega} \} \).
      We get the following.

      \begin{cor}\label{cor:infinite-partition}
        Let \( (\oeo)^\omega \) carry the box
        or the product topology.
        Then for any non-meager set \( O \subseteq (\oeo)^\omega \)
        with the Baire property
        and any partition \( \ms A \)
        of \( O \) into meager sets,
        there exists \( \ms B \subset \ms A \)
        such that the union \( \bigcup \ms B \) does not have the Baire property.
      \end{cor}

      The same argument works for the finite powers and the stem-finite topology,
      which gives an alternative proof of Theorem~\ref{thm:finite-partition}.
      Just as with Corollary~\ref{cor:finite-luzin},
      applying~\cite[Lemma~2]{EmerykFrankiewiczKulpa1} yields the following.

      \begin{cor}\label{cor:infinite-luzin}
        Let \( (\oeo)^\omega \) carry the box
        or the product topology.
        For any function \( f \colon (\oeo)^\omega \to Y \),
        where \( Y \) is a space with a \(\sigma\)-disjoint base,
        with the Baire property,
        there exists a meager set \( S \)
        such that \( f \restr_{(\oeo)^\omega \setminus S} \) is continuous.
      \end{cor}
    }

    \subsection{Embeddings into the Ellentuck space}\label{subsection:infinite-embeddings}{
      With the stem-finite topology
      \( (\oeo)^\omega \)
      is homeomorphic
      to a closed nowhere dense subspace of \( \oeo \).
      Let \( \ms D = \{ D_m \colon m \in \omega \} \)
      be a partition of \( \omega \) into infinite sets.
      For \( s \in \olo \) and \( A \in \oeo \) with \( \max s < \min A \), let
      \[
        \elr s A {\ms D} =
        \{ B \in \el s A \colon |B \cap D_m| = \omega \mbox{ for } m \in \omega \}.
      \]
      If \( A \in \oeo \setminus \elr \emptyset \omega {\ms D} \),
      then \( |A \cap D_m| < \omega \) for some \( m \in \omega \),
      so \( \eo A \cap \elr \emptyset \omega {\ms D} = \emptyset \).
      Thus,
      \( \elr \emptyset \omega {\ms D} \)
      is closed in \( \oeo \).
      Now let \( \el s A \) be an Ellentuck neighborhood.
      Choose \( m \in \omega \) such that \( |A \setminus D_m| = \omega \).
      Then,
      \( \el s {A \setminus D_m} \cap \elr \emptyset \omega {\ms D} = \emptyset \).
      Thus,
      the set \( \elr \emptyset \omega {\ms D} \)
      is nowhere dense.

      \begin{prp}\label{prp:infinite-stem-finite-homeo}
        The function \( h \colon (\oeo)^\omega \to \elr \emptyset \omega {\ms D} \)
        given by
        \[
          h(X) = \bigcup\limits_{m \in \omega} N(D_m)[X(m)]
        \]
        is a homeomorphism.
      \end{prp}
      \begin{proof}
        Since \( \ms D \) is a partition of \( \omega \),
        the function \( h \) is a bijection.

        Let \( \el o X \) be a stem-finite Ellentuck cube.
        Then \( \sum\limits_{m \in \omega} |o(m)| \)
        is finite.
        Put \( s = \bigcup\limits_{m \in \omega} N(D_m)[o(m)] \)
        and \( A = h(X) \).
        Then
        \[
          h[\el o X] = \{ B \in \elr \emptyset \omega {\ms D}
          \colon s \subseteq B \subseteq s \cup A \}.
        \]
        Put \( t = A \setminus (s \cup (A / s)) \).
        Thus,
        the image
        \[
          h[\el o X] =
          \bigcup\limits_{t' \subseteq t} \elr {s \cup t'} {A / s} {\ms D}
        \]
        is open in \( \elr \emptyset \omega {\ms D} \).

        Let \( \el s A \) be an Ellentuck neighborhood
        that meets \( \elr \emptyset \omega {\ms D} \).
        Put \( A_m = A \cap D_m \)
        and \( s_m = s \cap D_m \)
        for \( m \in \omega \).
        Then each \( A_m \) is infinite,
        and since \( s \) is finite,
        \( s_m \neq \emptyset \)
        only for finitely many \( m \in \omega \).
        Thus, the preimage
        \[
          h^{-1}[\elr s A {\ms D}] =
          \prod\limits_{m \in \omega}
          \el {N(D_m)^{-1}[s_m]} {N(D_m)^{-1}[A_m]}
        \]
        is open in \( (\oeo)^\omega \).
      \end{proof}

      A natural question arises:
      does \( (\oeo)^\omega \)
      with the other two topologies
      embed into the Ellentuck space?
      It turns out that out of the three topologies on \( (\oeo)^\omega \)
      under our consideration
      the stem-finite topology is the only one
      for which it is the case.
      For the box topology,
      this happens because the Ellentuck space is first countable
      whilst the box topology is not.
      For the product topology,
      we need the following.

      \begin{prp}\label{prp:compact-countable}
        Every second countable subspace of \( \oeo \) is countable.
        In particular,
        every compact subset of \( \oeo \) is countable.
      \end{prp}
      \begin{proof}
        Let \( Y \subseteq \oeo \)
        be second countable,
        and fix a countable base
        \( \{ U_n \colon n \in \omega \} \)
        of \( Y \).
        For any \( A \in Y \),
        choose \( n_A \in \omega \)
        such that \( A \in U_{n_A} \subseteq \eo A \).
        If \( n_A = n_B \)
        for \( A, B \in Y \),
        then \( A \in \eo B \)
        and \( B \in \eo A \),
        so \( A = B \).
        Thus, \( Y \) is countable.

        If \( Y \) is compact,
        then the Ellentuck and the classical topology coincide on \( Y \).
        Indeed,
        the identity mapping on \( Y \)
        is continuous from the Ellentuck topology
        to the classical topology,
        so by compactness,
        it is a homeomorphism.
        Thus, \( Y \) is second countable.
      \end{proof}

      This immediately rules out the product topology
      embedding into the Ellentuck space,
      since it contains a homeomorphic copy of the Cantor set \( 2^\omega \).
      For more on subspaces of the Ellentuck space,
      see~\cite{NowikReardon},
      where it is shown that
      every non-empty perfect subset of the Ellentuck space
      contains a closed copy of the Sorgenfrey line
      or of the rationals.
    }
  }

\end{document}